\documentclass[a4paper,11pt]{amsart}
\usepackage[T1]{fontenc}
\usepackage{lmodern}
\usepackage{amsmath,amssymb,amsthm,mathtools}
\usepackage{needspace}
\usepackage[margin=25mm]{geometry}
\usepackage[colorlinks=true,linkcolor=blue,citecolor=blue,urlcolor=blue]{hyperref}
\hypersetup{pdftitle={Bi-Lipschitz homeomorphisms between the unit ball and the unit sphere of classical sequence spaces},
 pdfauthor={Yipeng Zhang},pdfsubject={Nonlinear geometry of Banach spaces}}
\numberwithin{equation}{section}
\newcommand{\N}{\mathbb N}
\newcommand{\Z}{\mathbb Z}
\newcommand{\R}{\mathbb R}
\newcommand{\Rp}{\mathbb R_+}
\newcommand{\BL}{\simeq_{\mathrm{BL}}}
\newcommand{\id}{\mathrm{id}}
\newcommand{\norm}[1]{\lVert #1\rVert}
\newcommand{\eps}{\varepsilon}
\DeclareMathOperator{\Lip}{Lip}
\DeclareMathOperator{\Int}{int}
\DeclareMathOperator{\dist}{dist}
\date{}

\newtheorem{lemma}{Lemma}[section]
\newtheorem{theorem}[lemma]{Theorem}
\newtheorem{proposition}[lemma]{Proposition}
\newtheorem{corollary}[lemma]{Corollary}
\theoremstyle{remark}
\newtheorem{remark}[lemma]{Remark}

\title[Unit balls and spheres of classical sequence spaces]{Bi-Lipschitz homeomorphisms between the unit ball\\
and the unit sphere of classical sequence spaces}
\author{Yipeng Zhang}
\address{School of Mathematical Sciences, Xiamen University, Xiamen 361005, China}
\email{19020250157654@stu.xmu.edu.cn}

\begin{document}

\begin{abstract}
For $X=c_0$ or $X=\ell_p$, $1\le p\le\infty$, $p\ne2$,
we construct a bi-Lipschitz homeomorphism of the closed unit
ball of $X$ onto its unit sphere.
For $1<p<\infty$, $p\ne2$, the restriction to the sphere
can be chosen to be an isometric embedding.
For $\ell_1$, $c_0$ and $\ell_\infty$, we give explicit
formulas for this map and its inverse.
We also show that the closed unit ball of every Banach space
containing a complemented copy of one of the above spaces
is bi-Lipschitz homeomorphic to its unit sphere.
\end{abstract}
\maketitle

\section{Introduction}\label{intro}

Let $B_X$ and $S_X$ denote the closed unit ball and the unit sphere of a Banach space $X$, both with the norm metric.
We write $M\BL N$ if there is a Lipschitz bijection from $M$ onto $N$ whose inverse is Lipschitz.

Benyamini and Sternfeld~\cite{BS} proved that every infinite-dimensional normed space admits a Lipschitz retraction $R:B_X\to S_X$.
Such a retraction identifies $0$ and $R(0)$.
Benyamini~\cite[Problem~2.2]{Be} asked whether $B_X$ and $S_X$ are bi-Lipschitz homeomorphic and posed the corresponding question for uniform homeomorphisms.

The answer to the first question depends on $X$.
As Benyamini observed, the real Gowers--Maurey space~\cite{GM} gives a negative answer.
Suppose that $g$ were a bi-Lipschitz embedding of its ball into its sphere.
Since the space is separable and reflexive, applying~\cite[Theorem~2.7]{Be} to $x\mapsto g(x/\max(1,\norm x))$ gives a point of G\^ateaux differentiability in the open ball.
This derivative would be bounded below, and a functional norming the image of the point would vanish on its range.
This would embed the space linearly into a proper subspace, contradicting~\cite{GM}.

For infinite-dimensional Hilbert spaces, Hamad~\cite[Theorem~1.1]{Ha} has proposed a bi-Lipschitz homeomorphism which preserves distances on the sphere.
For spaces containing a complemented copy of $\ell_p$, $1\le p<\infty$, his Corollary~5.2 gives a uniform homeomorphism.
We consider the bi-Lipschitz question for the other classical sequence spaces.

\begin{theorem}\label{main}
Let $X$ be a real or complex sequence space of the form $c_0$ or $\ell_p$,
where $1\le p\le\infty$ and $p\ne2$ in the latter case.
Then the closed unit ball $B_X$ and the unit sphere $S_X$ are
bi-Lipschitz homeomorphic.

Moreover, if $X=\ell_p$ with $1<p<\infty$ and $p\ne2$, there exists
a bi-Lipschitz homeomorphism $F:B_X\to S_X$ such that
\begin{equation}\label{trace}
 F(x_1,x_2,\ldots)=(x_1,0,x_2,0,\ldots)
 \qquad ((x_n)_{n=1}^{\infty}\in S_X).
\end{equation}
In particular, the restriction of $F$ to $S_X$ is an isometric embedding.
\end{theorem}

We prove the theorem for real sequence spaces.
The complex case follows by interleaving the real and imaginary parts
and applying the radial change of norm described below.
The choice of the real map that yields~\eqref{trace} in the complex case
is explained in Section~\ref{lpsec}.

Thus in~\eqref{trace} the open ball maps onto the unit vectors with a nonzero even coordinate.

Write $\Rp=[0,\infty)$ and let $(e_n)_{n\ge1}$ denote the standard coordinate vectors.

Section~\ref{lpsec} treats $\ell_p$, $1<p<\infty$, $p\ne2$, by a half-space construction at dyadic scales.
Section~\ref{onesec} treats $\ell_1$ by a reversible recursion.
Section~\ref{zerosec} gives one formula for both $c_0$ and $\ell_\infty$.

Unless a metric is specified, we use the maximum metric on finite products.
The notation $a\lesssim b$ means $a\le Cb$ with a constant independent of the variables under consideration, and $a\asymp b$ means that both inequalities hold.
Constants may depend on $p$.

For unit vectors $u,v$ and $0\le r\le s$ we have
\begin{equation}\label{polar}
 \norm{ru-sv}\le s-r+r\norm{u-v}\le 3\norm{ru-sv}.
\end{equation}
The second inequality follows from $s-r\le\norm{ru-sv}$ and $r\norm{u-v}\le\norm{ru-sv}+s-r$.
Thus a bi-Lipschitz homeomorphism of spheres extends radially to the closed balls.
In particular, if $T:X\to Y$ is a real-linear isomorphism, then
\begin{equation}\label{transfer}
       R_T(x)=\norm x\,Tx/\norm{Tx}\quad (x\ne0),\qquad R_T(0)=0
\end{equation}
is a bi-Lipschitz homeomorphism from $B_X$ onto $B_Y$ taking $S_X$ onto $S_Y$.
This allows us to pass to equivalent norms.

For the complex sequence spaces, the map
\[
 Lx=(\operatorname{Re}x_1,\operatorname{Im}x_1,\operatorname{Re}x_2,\operatorname{Im}x_2,\ldots)
\]
is a real-linear isomorphism onto the corresponding real space.
If $F$ and $f$ are the real ball and half-space maps, then $R_L^{-1}FR_L$ and $(\id_{\Rp}\times L^{-1})fL$ give the complex versions.
We explain the choice of the real map for~\eqref{trace} in Section~\ref{lpsec}.

\section{The spaces \texorpdfstring{$\ell_p$, $1<p<\infty$, $p\ne2$}{ℓp, 1 < p < ∞, p ≠ 2}}\label{lpsec}

Ives~\cite[Theorem~2.2]{Iv} related the Hilbert space problem to the existence of a bi-Lipschitz homeomorphism onto a closed half-space.
The following half-space theorem, with prescribed values on the boundary hyperplane, is the main step for $\ell_p$.

\begin{theorem}\label{half}
Let $X=\ell_p(\N;\R)$, where $1<p<\infty$ and $p\ne2$.
Let $J:X\to X$ be the linear isometry determined by $Je_n=e_{k_n}$, where $k_1<k_2<\cdots$ and $\N\setminus\{k_n:n\ge1\}$ is infinite.
There is a bi-Lipschitz homeomorphism
\[
 f:X\longrightarrow\Rp\times X,\qquad f^{-1}(0,h)=Jh\quad(h\in X).
\]
\end{theorem}

We first reduce the ball--sphere problem to a half-space problem.
The reduction also applies in Section~\ref{zerosec}.
When $U$ is isomorphic to a hyperplane, Nahum's criterion~\cite[Theorem~2.12]{Be} identifies $B_U\BL S_U$ with transitivity of the bi-Lipschitz self-maps of $B_U$.
The following version of the inversion argument of~\cite{Iv} uses a prescribed hyperplane.

\begin{proposition}\label{inversion}
Let $Y$ be a closed real hyperplane in $U$. Then
\[
 B_U\BL S_U\quad\Longleftrightarrow\quad \Rp\times Y\BL Y .
\]
In particular $B_U\BL S_U$ implies $U\BL Y$.
\end{proposition}
\begin{proof}
By \eqref{transfer} we may work in $V=\R\oplus_2Y$. Put $e_0=(1,0)$ and $c=e_0/2$.

Set
\[
 P=c+(\{0\}\times Y),\qquad Q=c+(\Rp\times Y),\qquad
 I(z)=z/\norm z^2\quad(z\ne0).
\]
For nonzero $z,w$ we have
\begin{equation}\label{invertbound}
 \frac{\norm{z-w}}{3\norm z\norm w}\le\norm{I(z)-I(w)}
       \le\frac{3\norm{z-w}}{\norm z\norm w}.
\end{equation}
For $a=\norm z\ge b=\norm w$, the upper estimate follows from
\[
 \norm{I(z)-I(w)}
 \le \frac{\norm{z-w}}{a^2}+\frac{(a+b)(a-b)}{a^2b}.
\]
Apply it to $I(z),I(w)$ for the lower estimate. Since
\[
 \norm{I(t,y)-e_0}^2-1=\frac{1-2t}{\norm{(t,y)}^2},
\]
$I$ maps $Q$ onto $(e_0+B_V)\setminus\{0\}$ and $P$ onto $(e_0+S_V)\setminus\{0\}$.

Let $A:Q\to P$ be a bi-Lipschitz bijection. Comparing distances to a fixed base point in both directions gives $\norm{Az}\asymp\norm z$, since both norms are at least $1/2$.

By~\eqref{invertbound}, $IAI$ is bi-Lipschitz on the punctured sets.
Since $\norm{IAI(z)}\asymp\norm z$, the extension $(IAI)(0)=0$ preserves the two Lipschitz bounds up to a fixed factor.
Thus
\begin{equation}\label{Fformula}
        F_V(z)=(IAI)(e_0+z)-e_0
\end{equation}
is a bi-Lipschitz homeomorphism of $B_V$ onto $S_V$.

Conversely, postcompose a bi-Lipschitz bijection $e_0+B_V\to e_0+S_V$ with a self-map of $e_0+S_V$ taking the image of $0$ to $0$. Such a map is obtained by translating to $S_V$ and using \eqref{transfer} for a linear automorphism taking one unit vector to the other. Construct the automorphism on their span and extend by the identity on a closed complement.

The adjusted map $G$ satisfies $\norm{Gz}\asymp\norm z$. Hence $IGI$ gives $Q\BL P$.

Finally, angle doubling gives a bi-Lipschitz homeomorphism of the closed quadrant onto a closed half-plane. For an angular separation $\alpha\le\pi/2$, the ratio of unit chord lengths is $2\cos(\alpha/2)$. Apply \eqref{polar} and use $Y\BL\Rp\times Y$ twice to get
\[
 Y\BL\Rp^2\times Y\BL\R\times\Rp\times Y\BL\R\times Y\BL U .
\]
\end{proof}

\begin{remark}\label{invtrace}
Suppose $f:Y\to\Rp\times Y$ is bi-Lipschitz and onto with $f^{-1}(0,y)=Jy$ for a linear isometric embedding $J:Y\to Y$. In \eqref{Fformula} take
\[
 A(c+(t,y))=c+(0,f^{-1}(t,y)),\qquad D(t,y)=(t,Jy).
\]
On $P$ we have $A=D$. Since $D$ fixes $e_0$ and commutes with $I$, $F_V|_{S_V}=D|_{S_V}$. The extension at zero gives the identity also at $-e_0$.
\end{remark}

Fix $1<p<\infty$, $p\ne2$, and put $X=\ell_p(\N;\R)$, $B=B_X$ and $S=S_X$.
We write $e=e_1$, $V=\{x\in X:x_1=0\}$ and $N(z)=z/\norm z$ for $z\ne0$.
We will first construct a bi-Lipschitz homeomorphism of $B$ onto $S\times B$ taking $S$ onto $S\times S$.
To make the two boundary parametrizations agree, we need to interchange the factors of $S\times S$ continuously.
The same interchange will allow us to pass between consecutive dyadic scales.

A \emph{uniform isotopy} on $(M,d)$ is a family of bijections $A_t:M\to M$, $0\le t\le1$, with
\begin{equation}\label{uniform}
 \sup_t\big(\Lip A_t+\Lip A_t^{-1}\big)<\infty,\qquad
 \sup_z d(A_tz,A_sz)\le C|t-s|.
\end{equation}
Inversion, bi-Lipschitz conjugation, finite composition and concatenation preserve these bounds, with possibly different constants.

\begin{lemma}\label{flip}
There is a uniform isotopy $(A_t)_{0\le t\le1}$ on $S\times S$ from the identity to $\tau(x,y)=(y,x)$.
\end{lemma}
\begin{proof}
We exchange the factors in one chart. Two moving points will let us confine the remaining map to a single cap in the second factor.

By~\cite{BS} we can choose Lipschitz retractions $P:B\to S$ and $P_V:B_V\to S_V$. With $r=1/4$ put
\[
 R(s,v)=\left(-(1-r^p)^{1/p},-rP_V\left(\frac{v}{\max(r,\norm v)}\right)\right)
 \qquad ((s,v)\in S).
\]
The Lipschitz map $R$ has constant negative first coordinate, so its image
stays a positive distance from $e$. We claim that
$\gamma:=\inf_{x\in S}\norm{x-R(x)}>0$.

Otherwise, there is a sequence $x_n=(s_n,v_n)\in S$
such that $\norm{x_n-R(x_n)}\to0$. Put
$u_n=v_n/\max(r,\norm{v_n})$.
Since $P_V(u_n)\in S_V$, the second coordinate gives
\[
    \norm{v_n+rP_V(u_n)}\to0,
    \qquad \norm{v_n}\to r.
\]
For sufficiently large $n$, set $w_n=v_n/\norm{v_n}$.
Then $w_n\in S_V$, $\norm{u_n-w_n}\to0$ and $P_V(w_n)=w_n$.
The Lipschitz property of $P_V$ yields
\[
    \norm{P_V(u_n)-w_n}
    \le \Lip P_V\,\norm{u_n-w_n}\to0.
\]
It follows that $\norm{rP_V(u_n)-v_n}\to0$.
Combining the two estimates, we obtain the contradiction
\[
    2\norm{v_n}
    \le \norm{v_n+rP_V(u_n)}+\norm{v_n-rP_V(u_n)}
    \longrightarrow0,
    \qquad \norm{v_n}\to r>0.
\]

Set $w=R(e)$. We construct bijections $K_{x,t}:S\to S$, jointly Lipschitz in $x,t$ and the sphere variable, as are their inverses, with
\begin{equation}\label{K}
 K_{x,0}=\id,\qquad K_x=K_{x,1},\qquad K_xe=x,\quad K_xw=R(x).
\end{equation}
For $\norm a\le1/4$, $D_a z=N(z+a)$ has inverse $D_a^{-1}y=\lambda y-a$, where $\norm{\lambda y-a}=1$ has a unique positive solution in $[3/4,5/4]$. Convexity gives a secant slope at least $3/5$ from $0$ to $\lambda$. Thus for a second solution $\lambda'\ge\lambda$ with data $(a',y')$,
\[
 \tfrac35(\lambda'-\lambda)\le\norm{\lambda'y-a}-1
       \le\tfrac54\norm{y'-y}+\norm{a'-a}.
\]
Both $D_a$ and its inverse are therefore jointly Lipschitz.

Follow the pair $(c,R(c))$ with $c=P((1-t)e+tx)$. Subdivide time so finely that on each interval both points move by at most $\eps$. If $p_1,p_2$ are their initial positions on that interval and $a_1,a_2$ their displacements up to time $t$, use
\[
 z\longmapsto D_{b(z)}z,\qquad
 b(z)=\sum_{i=1}^2(1-3\norm{z-p_i}/\gamma)^+a_i .
\]
The supports are disjoint, so the two points move as prescribed. Since $\Lip b\le6\eps/\gamma$, for sufficiently small $\eps$ the inverse equation $z=D_{b(z)}^{-1}y$ is a uniform contraction in $z$. The contraction estimate gives Lipschitz dependence of the fixed point on the data. Composing the successive motions gives \eqref{K}.

In both factors, use the local chart $u\mapsto N(-e+u)$ at $-e$. Let $R_t$ rotate each consecutive pair of coordinates of $V$ through the angle $\pi t$.
For $u,v\in V$, set
\[
 b=\tfrac12(u+v),\qquad d=\tfrac12(u-v),\qquad
 L_t(u,v)=(b+R_td,b-R_td).
\]
The operators $L_t$ and their inverses on $V\oplus_\infty V$ are uniformly bounded and Lipschitz in $t$, and $L_1$ is the flip.

Let $\eta$ be a Lipschitz cutoff equal to one near zero and supported in a smaller chart ball. The maps
\[
 z\longmapsto\norm z\,\frac{L_{t\eta(\norm z)}z}{\norm{L_{t\eta(\norm z)}z}}
\]
fix zero by extension and preserve radii. Their inverses use the opposite angle. By \eqref{polar} they give a uniform isotopy, extended by the identity outside the chart. Its endpoint equals $\tau$ on $U\times U$ for some neighborhood $U$ of $-e$.

We may compress the complement of an arbitrarily small cap $C$ about $e$ into $U$ by a bi-Lipschitz map of $S$ onto itself. Pass radially to the sum norm on $\R\oplus V$ and write points as $(1-s,m(s)u)$ with $m(s)=\min(s,2-s)$, $0\le s\le2$, $u\in S_V$. Replace $s$ by an increasing piecewise linear homeomorphism sending a small positive number close to $2$. This preserves $m(s)$ up to fixed factors, so \eqref{polar} applies.

Conjugate the local isotopy by this compression in both factors. Its endpoint $A_{\rm loc}$ agrees with $\tau$ off $(C\times S)\cup(S\times C)$. The bi-Lipschitz map
\[
 H(x,y)=(a,K_a^{-1}y),\qquad a=K_yx,
\]
is a composition of two invertible coordinate changes. We have $H(e,y)=(y,e)$, while for $H(x,e)$ the second coordinate satisfies
\[
 \norm{K_a^{-1}e-w}\gtrsim\norm{e-K_aw}=\norm{e-R(a)}\ge1 .
\]
Thus for $C$ small, $H$ sends the two strips away from $S\times\{w\}$. Hence $H A_{\rm loc}^{-1}\tau H^{-1}$ fixes $S\times U_w$ for some neighborhood $U_w$ of $w$.

Moving $w$ to $-e$ by a normalized linear automorphism gives a conjugate $D_0$ of $A_{\rm loc}^{-1}\tau$ fixing $S\times U_{-e}$ for a neighborhood $U_{-e}$ of $-e$. Put $C_0=\{x:\norm{x-e}<1/10\}$. Choose a compression $c$ with $c(S\setminus C_0)\subset U_{-e}$. Then
\[
 D=(\id\times c^{-1})D_0(\id\times c)
\]
fixes the complement of $S\times C_0$.

Index the coordinates by $\Z\times\{1,2\}$ with $e$ at $(0,1)$. The shift of the two-dimensional blocks is a product of the reflections $n\mapsto-n$ and $n\mapsto1-n$. Each reflection exchanges disjoint pairs of blocks. As for $L_t$, rotate their half-differences and normalize radially to obtain a uniform isotopy $U_t$ from the identity to the shift.

Put $V_t=\id\times U_t$ and $C_n'=V_1^n(S\times C_0)$ for $n\in\Z$. These sets have pairwise distance at least $2^{1/p}-1/5$.
Define
\[
 Q(z)=
 \begin{cases}
 V_1^n D V_1^{-n}(z),&z\in C_n',\quad n\ge0,\\
 z,&\text{otherwise}.
 \end{cases}
\]
Each conjugate preserves its cap and has the same Lipschitz bounds as $D$. For different caps use separation and boundedness, and for a point outside all caps use the global conjugate on the other point's cap. This proves both Lipschitz estimates for $Q$.

Cancellation on $C_n'$ for $n\ge1$ gives $QV_1Q^{-1}V_1^{-1}=D$. Replacing $V_1$ by $V_t$ joins the identity to $D$. Conjugating back and composing with the isotopy for $A_{\rm loc}$ gives the required path $A_t$.
\end{proof}

\begin{remark}\label{cap}
The last argument in one factor shows that any bi-Lipschitz self-map of $S$ fixing a nonempty open set pointwise is uniformly isotopic to the identity.
\end{remark}

\begin{proposition}\label{pair}
There is a bi-Lipschitz homeomorphism $F:B\to S\times B$ such that $F(S)=S\times S$.
In particular $S\BL S\times S$, and hence $S\BL S^n$ for every integer $n\ge1$.
\end{proposition}
\begin{proof}
We construct two embeddings, one in each direction, whose composite is a homothety of ratio $1/2$. Matching the two complementary regions will then suffice at every scale.

We call a space quasiconvex if points at distance $d$ can be joined by a path of length $\le Cd$. If a map has Lipschitz constant at most $L$ on each member of a finite closed cover of such a space, it has Lipschitz constant at most $CL$ on the whole space.
Follow the path to its last visit to the first piece, then choose a piece visited arbitrarily soon afterwards. Closedness places the switching point in both pieces. No piece recurs, so summing gives the bound.

All the norm spheres used below are quasiconvex. For distances below $1/2$, normalize the joining segment. Otherwise go via a unit vector annihilated by norming functionals at both endpoints. On each segment the norm is at least $\max(1-t,2t-1)\ge1/3$, with $t$ measured from the endpoint. Products and bi-Lipschitz images inherit quasiconvexity. Removing an open set with quasiconvex boundary preserves it, by detouring along that boundary from the first to the last crossing.

We use radial coordinates in bounded closed convex bodies about interior points. The gauge about such a point is Lipschitz by subadditivity and comparable to the norm. Thus \eqref{polar} gives bi-Lipschitz radial parametrizations of the bodies and their boundaries. Interlacing identifies the ambient spaces below linearly with $X$ up to equivalent norms.

For our two models put
\[
 D=[0,1]\times B,\quad c=(1/2,0),\quad Y=\partial D,\qquad
 C=[-1,1]\times B,\quad\Lambda=\partial C .
\]
We seek a map of the pair $(Q,\Sigma)$ onto $(M,\Omega)$, where
\[
 Q=B\times D,\quad\Sigma=\partial Q=(S\times D)\cup(B\times Y),
 \qquad M=\Lambda\times D,\quad\Omega=\Lambda\times Y .
\]
Write $q=(0,c)\in Q$ and $M^\circ=\Lambda\times\Int D$, so that $\Omega=M\setminus M^\circ$.
For $x\in B$, $r=\norm x$, use the charts
\begin{align*}
 \beta_+(x)&=(1,x),&
 \beta_-(x)&=\begin{cases}(-1,2x),&r\le1/2,\\(4r-3,x/r),&r\ge1/2,\end{cases}\\
 \theta_-(x)&=(0,x),&
 \theta_+(x)&=\begin{cases}(1,2x),&r\le1/2,\\(2-2r,x/r),&r\ge1/2.\end{cases}
\end{align*}
Each pair covers its boundary and agrees precisely along $S$. These are bi-Lipschitz charts by \eqref{polar}. Across a face and a side, join $(a,z)$ to $(t,u)$ via $(a,u)$, with both steps bounded by the initial distance.

Choose a radial bi-Lipschitz homeomorphism $j:B\to D$ taking $S$ onto $Y$. Define $f:Y\to\Lambda$ by $f\theta_\pm=\beta_\pm$. Finite gluing gives both Lipschitz bounds for $f$.

We first define $i:\Sigma\to\Omega$.
On $S\times D$ set
\begin{equation}\label{iA}
 i(s,d)=(f(j(s)),\theta_-(j^{-1}d)).
\end{equation}
On $B\times Y$ start with $(x,y)\mapsto(f(y),\theta_+(x))$ and precompose it, for $r=\norm x\ge2/3$, with
\[
 (x,y)\longmapsto(rs',j(u')),\qquad
 (s',u')=A_{3r-2}(x/r,j^{-1}y),
\]
where $A_t$ is from Lemma~\ref{flip}. Use the identity below $2/3$. The change preserves $r$, so the inverse uses $A_{3r-2}^{-1}$, with both estimates from \eqref{uniform}. At $r=1$ the flip gives \eqref{iA}. The two images $\Lambda\times\theta_\pm(B)$ meet exactly along the common seam. Thus $i:\Sigma\to\Omega$ is bi-Lipschitz, with
\begin{equation}\label{iloc}
 i(x,\theta_+(u))=(\beta_+(u),\theta_+(x))\qquad(\norm x\le2/3).
\end{equation}

To extend this map to the interiors, we embed $Q$ in $M^\circ$ and realize $M$ inside a larger convex set.
Put $P=[-3,3]\times5B\times2B$, $p_0=(2,0,0)$ and $D^*=c+2(D-c)$. Use $w(r)=\max(r,5r-10)$ on $[0,3]$. For $\xi\in\Lambda$ and $(t,z)\in D^*$ let
\[
 \Theta(\xi,(t,z))=(r\xi_0,w(r)\xi_1,z),
 \qquad \xi=(\xi_0,\xi_1),\quad r=3/2+t .
\]
This is a bi-Lipschitz parametrization of $P\setminus((\Int C)\times2B)$. Indeed $1\le r\le3$ and the inverse at $(s,v,z)$ reads off $r=\max(|s|,w^{-1}(\norm v))$.

Let $\alpha_\pm(x,d)=(\beta_\pm(x),d)$ on $Q$. Since $w(r)=r$ up to $5/2$, the map $\varphi=\Theta\alpha_+$ takes $Q$ onto the convex body
\[
 K=\{(s,v,z):3/2\le s\le5/2,\ \norm v\le s,\ \norm z\le1\}.
\]
Put $K'=p_0+(K-p_0)/2$. Define $a:Q\to M^\circ$ by
\[
        \Theta a(z)=p_0+(\varphi(z)-p_0)/2.
\]
Here $K'\subset\Int K$ and $\Theta a(Q)=K'$. The first complementary region $M\setminus a(\Int Q)$ consists of $\alpha_-(Q)$ and the shell in $\alpha_+(Q)$ given by
\[
 \Phi(\sigma,t)=\Theta^{-1}\big(p_0+(1+t)(\varphi(\sigma)-p_0)/2\big),
 \quad \sigma\in\Sigma,\quad 0\le t\le1 .
\]
The second region $P\setminus\Theta(M^\circ)$ consists of $C\times2B$ and $\Theta(\Lambda\times(D^*\setminus\Int D))$. In these coordinates
\[
 \Theta(M^\circ)=\{(s,v,z)\in P:3/2<r<5/2,\ \norm z<1\},
 \qquad \Theta a(\Int Q)=\Int K'.
\]
Both sets are open in $P$, with respective boundaries $\Theta(\Omega)$ and $\Theta a(\Sigma)$. In particular $a(\Int Q)$ is open in $M$ with boundary $a(\Sigma)$.

We now match the two complementary regions.
Extend $f\circ j|_S$ radially to $J_0:B\to C$. With $i(\sigma)=(\xi,y)$ set
\begin{align*}
 L\Phi(\sigma,t)&=\Theta(\xi,c+(1+t)(y-c)),\\
 L\alpha_-(x,d)&=(J_0(x),2j^{-1}d).
\end{align*}
These formulas agree on $\Phi((s,d),1)=\alpha_-(s,d)$ for $s\in S$ by \eqref{iA}. This seam maps precisely onto $\Lambda\times2B$, the common face at $r=1$. Both pieces are bi-Lipschitz in the indicated radial coordinates. The two regions are quasiconvex by detouring along $a(\Sigma)$ and $\Theta(\Omega)$, respectively. Thus finite gluing gives a bi-Lipschitz bijection $L$ between them.

In particular $La=\Theta i$ on $\Sigma$.
To see that $m=Li$ maps $\Sigma$ onto $\partial P$, decompose $\Omega$ as $\alpha_+(B\times Y)\cup\alpha_-(B\times Y)$.
The first piece maps under $L$ to the part described by $r=3$ or $\norm z=2$ in the $\Theta$ coordinates, and the second maps to $C\times\partial(2B)$.

We need a homeomorphism $U:Q\to P$ with $U|_\Sigma=m$.
Let $\mu$ denote the gauge of $P-p_0$.
For $\sigma\in\Sigma$ write $v_\sigma=\varphi(\sigma)-p_0$ and put
\[
 J(\sigma,t)=p_0+
 \left(\frac{1-t}{2}+\frac{t}{\mu(v_\sigma)}\right)v_\sigma,\qquad 0\le t\le1 .
\]
This parametrizes $P\setminus\Int K'$ along rays from $p_0$.
The outer scale $1/\mu(v_\sigma)$ is bounded, Lipschitz and at least one.
The gauge of $K-p_0$ recovers the coefficient of $v_\sigma$, hence the direction and then $t$.
Thus $J$ is bi-Lipschitz.

For $\sigma=(x,\theta_+(u))$ near $(0,\theta_+(0))$, the ray reaches $s=3$ at scale two, so
\[
 J(\sigma,1)=(3,5x,4u)=m(\sigma).
\]
The last equality follows by applying \eqref{iloc} twice, since $i(\sigma)=\Phi((u,\theta_+(x)),1)$ and $w(3)=5$. Hence $k=m^{-1}J(\cdot,1)$ fixes an open set. Identify $\Sigma$ radially with $S$ and use Remark~\ref{cap} to join $\id$ to $k$ by a uniform isotopy $k_t$.

Write $h(z)=q+(z-q)/2$ on $Q$. Define $U:Q\to P$ by
\[
 U(hz)=\Theta a(z),\qquad
 U(q+(1+t)(\sigma-q)/2)=J(k_t^{-1}\sigma,t).
\]
The formulas agree at $t=0$ and give $U|_\Sigma=m$. Finite gluing proves both Lipschitz bounds. Thus $b=U^{-1}\Theta|_M$ embeds $M$ in $\Int Q$, with $ba=h$, and $\ell=U^{-1}L$ satisfies
\[
 \ell:M\setminus a(\Int Q)\longrightarrow Q\setminus b(M^\circ),
 \qquad \ell i(\sigma)=\sigma,\qquad \ell a(\sigma)=b i(\sigma).
\]

It remains to extend the construction from one shell to all smaller shells. Write $A=M\setminus a(\Int Q)$ and $D_1=Q\setminus b(M^\circ)$. Since $ba=h$, the two shells split as
\[
 Q\setminus h(\Int Q)=D_1\cup b(A),\qquad
 M\setminus ab(M^\circ)=A\cup a(D_1).
\]
The intersections are $b(\Omega)$ and $a(\Sigma)$, respectively. Define
\[
 F(z)=
 \begin{cases}
 \ell^{-1}(z),&z\in D_1,\\
 a\ell b^{-1}(z),&z\in b(A).
 \end{cases}
\]
At $z=b i(\sigma)$ both formulas give $a(\sigma)$. The deleted sets are open, with boundaries $h(\Sigma)$ and $ab(\Omega)$, by the preceding charts. Detours and finite gluing give a bi-Lipschitz bijection of shells with
\[
              F(\sigma)=i(\sigma),\qquad F(h\sigma)=ab\,i(\sigma).
\]

Extend by $F(q)=a(q)$ and
\[
 F(h^n z)=(ab)^n F(z)\qquad(n\ge1)
\]
for $z$ in the first shell. The boundary values ensure agreement. Since $(ab)^n=a h^{n-1}b$,
\[
 d_M((ab)^n v,(ab)^n v')\asymp 2^{-n}d_M(v,v')
 \qquad(v,v'\in M)
\]
uniformly in $n$. The nested closed sets $(ab)^n M$ contain $a(q)$ and have diameters tending to zero. Thus the shells exhaust both spaces except their centers, with uniform bounds in both directions and continuity at the centers.

A compact path avoiding the center meets only finitely many shells, so the finite gluing estimate applies along it.
If a path meets the center, apply this estimate up to its first visit and from its last visit, passing to the limit by continuity.
The two visits have the same image.
Quasiconvexity gives the global bounds for $F$ and $F^{-1}$.
Finally, identify $(Q,\Sigma)$ and $(D,Y)$ radially with $(B,S)$, and $\Lambda$ with $S$.
\end{proof}

We next pass from the ball to an unbounded space $E$.
Given a Lipschitz map $a:E\to B$, Proposition~\ref{pair} provides a sphere coordinate $P=\pi_1 F a$.
To identify all the sets $P^{-1}(x)$ with $P^{-1}(e)$, we will lift small motions of $S$ to maps of $E$.
The criterion below requires differentiability of $Z$ and only partial differentiability of the perturbation $G$ in its second variable.

Write $\Phi(x)=\norm x^p/p$, $j(x)=D\Phi(x)=(|x_k|^{p-2}x_k)_k$ with zero entries interpreted as zero, and $\beta=\min(1,p-1)$. In any $\ell_p$ space,
\begin{equation}\label{duality}
 \norm{j(x)-j(y)}_{p/(p-1)}
 \lesssim (\norm x+\norm y)^{p-1-\beta}\norm{x-y}^{\beta}.
\end{equation}
For $1<p<2$ use the $(p-1)$-H\"older bound for the scalar signed power. For $p>2$ apply the mean value theorem coordinatewise and then H\"older's inequality. A zero exponent always gives the factor one. As usual $(u\otimes f)v=f(v)u$.

Let $\chi:[0,1]\to[0,1]$ be zero through $2/5$, one from $4/5$ onwards, and affine in between.

\begin{lemma}\label{lift}
Let $E$ be a Banach space and $Z:E\to B$ a Lipschitz map with uniformly continuous Fr\'echet derivative. Suppose $G:E\times\tfrac14 B\to E$ satisfies $G(h,0)=0$, has a bounded partial derivative $D_bG$ which is uniformly continuous in $b$ near zero, uniformly in $h$, and
\[
          \Lip_h G(\cdot,b)\longrightarrow0\qquad(b\to0).
\]
Write $r=\norm{Z(h)}$, $\rho=\max(r,1/5)$ and $a=Z(h)/\rho$. If
\begin{equation}\label{test}
 M_h=DZ(h)D_bG(h,0)+\chi(r)a\otimes j(a)
\end{equation}
has a uniformly bounded inverse for all $h$, then $E\BL S\times Y$ for some nonempty closed $Y\subset E$.
\end{lemma}
\begin{proof}
Let $F$ be the map of Proposition~\ref{pair} and $P(h)=\pi_1 F(a(h))$.

Given a sufficiently small $d\in X$, we solve for $b$ in the equation
\begin{equation}\label{eqW}
 \begin{aligned}
 W(h,b,d)&=Z(h+G(h,b))-Z(h)\\
 &\quad+\chi(r)\big(\Phi(a+b)-\Phi(a)\big)(a+d)=\rho d .
 \end{aligned}
\end{equation}
We have $W(h,0,d)=0$ and $D_bW(h,b,d)\to M_h$ uniformly in $h$ as $(b,d)\to(0,0)$. Thus $b\mapsto b-M_h^{-1}(W-\rho d)$ is a $1/2$-contraction on a fixed small closed ball about zero and maps it into itself for all sufficiently small $d$. The solution satisfies $\norm b\lesssim\norm d$, and on the same ball
\[
 \norm{W(h,b,d)-W(h,b',d)}\gtrsim\norm{b-b'} .
\]

For fixed $b,d$ the Lipschitz constant of $W$ in $h$ tends to zero with $b$, uniformly in small $d$. Indeed, for any map $H$ with uniformly continuous derivative,
\[
 \Lip_x\big(H(x+v)-H(x)\big)\le\omega_{DH}(\norm v)
\]
on the relevant convex domains, by integration, where $\omega_{DH}$ is a modulus of continuity. Apply this to $\Phi$ on $2B$ and to $Z$ with the increment frozen at $v=G(h',b)$. Replacing $G(h',b)$ by $G(h,b)$ adds at most $\Lip(Z)\Lip_h G(\cdot,b)\norm{h-h'}$. The other factors are Lipschitz in $h$ and multiply a difference of size $O(\norm b)$.

Comparing solutions in \eqref{eqW} now gives $\Lip_h b(\cdot,d)=o(1)$ as $d\to0$ and $\Lip_d b(h,\cdot)\lesssim1$. Consequently
\[
 V(h,d)=G(h,b(h,d)),\qquad H_d(h)=h+V(h,d)
\]
satisfy $\Lip_h V\le1/2$ for small $d$ and $\Lip_d V\lesssim1$. Thus $H_d$ is bijective by contraction and both $H_d,H_d^{-1}$ are jointly Lipschitz in the point and $d$.

Equation~\eqref{eqW} gives
\[
 Z(H_d h)=\sigma(a+d),\qquad
 \sigma=\rho-\chi(r)\big(\Phi(a+b)-\Phi(a)\big).
\]
For small $d$, $\sigma\ge1/5$ with equality exactly when $r\le1/5$, since $\chi$ vanishes through $2/5$.

Let $\psi$ be a bi-Lipschitz self-map of $S$ sufficiently close to the identity in supremum distance.
The map $L=F^{-1}(\psi\times\id)F$ carries $S$ onto itself, and
\[
 \sup_{z\in B}\norm{L(z)-z}
 \le \Lip(F^{-1})\sup_{x\in S}\norm{\psi(x)-x}.
\]
Take $d=L(a)-a$ and set $U_\psi h=H_d h$.
If $\sigma=1/5$, then $\norm{Z(H_d h)}\le1/5$.
If $\sigma>1/5$, then $a,L(a)\in S$ and $\norm{Z(H_d h)}=\sigma$.
In both cases $a(U_\psi h)=L(a)$ and consequently $PU_\psi=\psi P$.

To invert at $h'$, put $a'=a(h')$, $v=L^{-1}a'$, $d=a'-v$ and $h=H_d^{-1}h'$. We have
\[
 a(h)=v+(\lambda-1)a',\qquad \lambda=\rho(h')/\sigma .
\]
If $\lambda>1$, then $a',v\in S$ and $j(v)a'\ge1-\norm d>0$, contradicting $j(v)a(h)\le1$. If $\lambda<1$, then $\sigma>1/5$, yet
\[
 1=\norm{a(h)}=\norm{\lambda v+(1-\lambda)(v-a')}
 \le\lambda+(1-\lambda)\norm d<1 .
\]
Hence $a(h)=v$, verifying the inverse. Both formulas preserve joint Lipschitz dependence on any parameters of $\psi,\psi^{-1}$.

Finally, subdivide the paths $K_{x,t}$ in~\eqref{K} into a common finite number of intervals so that each $K_{x,t_{i+1}}K_{x,t_i}^{-1}$ has sufficiently small displacement.
Composing the corresponding lifts gives $PU_x=K_xP$.
Both $U_x$ and its inverse are jointly Lipschitz in $x$ and the point of $E$.
Since $K_xe=x$,
\[
 P\big(U_{P(h)}^{-1}h\big)=K_{P(h)}^{-1}P(h)=e.
\]
Thus $Y=P^{-1}(e)$ is nonempty and closed.
The mutually inverse Lipschitz maps are
\[
    h\longmapsto(P(h),U_{P(h)}^{-1}h),\qquad (x,y)\longmapsto U_x y .
    \qedhere
\]
\end{proof}

We now construct a map $Z$ for which the criterion can be verified explicitly.
Put $E=\ell_p(\N;X)$ and fix $0<\delta<1/2$. Constants implicit in $\lesssim$ below depend only on $p$ unless otherwise indicated. For $h\in E$ set $h_0=e$ and define, for $i\ge1$,
\begin{equation}\label{energy}
 \begin{aligned}
 r_i&=\norm{h_i},\quad r_0=1,\quad
 a_i=s_i^p=r_i^p+\delta^p\frac{r_{i-1}^p}{1+r_{i-1}^p},\\
 T_i&=\sum_{j\ge i}a_j,\qquad w_i=\exp(-T_i),\qquad
 Z(h)=\sum_{i\ge1}w_i s_i^{p-1}h_i .
 \end{aligned}
\end{equation}
The preceding coordinate contributes a positive weight when $h_i=0$ and $h_{i-1}\ne0$. The exponential makes the contribution of the terms preceding a large tail small.

\begin{lemma}\label{regular}
The map $Z:E\to B$ is Lipschitz with uniformly $\beta$-H\"older derivative.
\end{lemma}
\begin{proof}
For $c>0$ the inequality $ca_i\le e^{ca_i}-1$ yields
\begin{equation}\label{tel}
 \sum_i e^{-cT_i}a_i\le c^{-1}\sum_i(e^{-cT_{i+1}}-e^{-cT_i})\le c^{-1}.
\end{equation}
Since $\norm{s_i^{p-1}h_i}\le a_i$, the case $c=1$ gives absolute convergence and $\norm{Z(h)}\le1-e^{-T_1}<1$.

Let $U=X\oplus_p X$, $L(x)=x/(1+\norm x^p)^{1/p}$ and
$y_i=(h_i,\delta L(h_{i-1}))$. Then $s_i=\norm{y_i}$. The map $h\mapsto y$ into $\ell_p(\N;U)$ is Lipschitz with uniformly $\beta$-H\"older derivative. Indeed, with $z=L(x)$,
\[
 DL(x)=(1+\norm x^p)^{-1/p}(I-z\otimes j(z)).
\]
This bounds $DL$, so $L$ is Lipschitz. The scalar prefactor is bounded and Lipschitz, hence \eqref{duality} gives the H\"older estimate for $DL$. The coordinatewise derivative has the same uniform estimates by summing the $p$th powers of the remainders.

We can therefore work in the variable $y$. Write $B_i=B_0(y_i)$ where $B_0(u)=\norm u^{p-1}\pi_1 u$, so $Z=\sum w_i B_i$. For $u\ne0$,
\[
 DB_0(u)=\norm u^{p-1}\big(\pi_1+(p-1)\pi_1 N(u)\otimes j(N(u))\big),
\]
and $DB_0(0)=0$. For an increment $v$ with $\tau=\norm v_p\le1$ put $l_i=s_i+\norm{v_i}$. Write $\Delta H=H(y+v)-H(y)$ for changes. By \eqref{duality} and \eqref{polar},
\begin{align*}
 \norm{DB_0(y_i)}&\lesssim s_i^{p-1},&
 \norm{\Delta B_i}&\lesssim l_i^{p-1}\norm{v_i},\\
 \norm{\Delta DB_0(y_i)}&\lesssim l_i^{p-1-\beta}\norm{v_i}^\beta .
\end{align*}
For the last estimate use the size bound if $\norm{v_i}\ge s_i/2$ and otherwise compare directions at the smaller radius.

The weights are restrictions to tails of $u\mapsto e^{-\norm u^p}$, whose derivative is $-p e^{-\norm u^p}j(u)$. Thus for some $c=c_p>0$,
\[
 w_i+\norm{Dw_i}\lesssim e^{-cT_i},\qquad
 |\Delta w_i|+\norm{\Delta Dw_i}\lesssim e^{-cT_i}\tau^\beta .
\]
Along the segment the tail energy is at least $2^{1-p}T_i-1$, and polynomial factors in $T_i$ are absorbed by decreasing $c$.

Set $F_n=\sum_{i\le n}w_iB_i$. For $u\in\ell_p(\N;U)$,
\[
 DF_n(y)u=\sum_{i\le n}\big((Dw_i(y)u)B_i+w_iDB_0(y_i)u_i\big).
\]
In the measure with masses $e^{-cT_i}$ the $\ell_p$ norms of $(l_i)$ and $(\norm{v_i})$ are $O(1)$ and $O(\tau)$ by \eqref{tel}. Applying H\"older to the product rule gives, uniformly in $n$,
\[
 \norm{DF_n(y)}\lesssim1,\qquad
 \norm{\Delta DF_n}\lesssim\tau^\beta .
\]
In particular the term with a changed local derivative is bounded using
\[
 \sum_i e^{-cT_i} l_i^{p-1-\beta}\norm{v_i}^\beta\norm{u_i}
 \lesssim \tau^\beta\norm u_p .
\]
At fixed $y$, write $b_n=\sum_{i>n}s_i^p$. The two terms of the product rule give
\[
 \sup_{m>n}\norm{DF_m(y)-DF_n(y)}
 \lesssim b_n+b_n^{1-1/p}\longrightarrow0.
\]
Passing to the limit in the uniform Taylor estimate, with remainder $O(\tau^{1+\beta})$, proves the lemma.
\end{proof}

The term involving $h_{i-1}$ in~\eqref{energy} ensures that even a sequence of finite support has a tail on which we can vary $Z$ in every direction.

\begin{theorem}\label{split}
For $E=\ell_p(\N;X)$ there are a nonempty closed set $Y\subset E$ and a bi-Lipschitz homeomorphism $\Theta:E\to S\times Y$.
\end{theorem}
\begin{proof}
We apply Lemma~\ref{lift} to \eqref{energy}. We will choose $G$ so that, after rescaling, $DZ(h)D_bG(h,0)$ differs from the identity by a rank-one operator and a uniformly small error.

We first choose the tail on which to perturb $h$. Let $\omega$ be one on $[0,\delta]$, zero on $[2\delta,\infty)$ and affine in between. Set
\[
 R_i=\Big(\sum_{j\ge i}r_j^p\Big)^{1/p},\qquad Q_i=\omega(R_i),
 \qquad m=\sum_i w_i Q_i a_i .
\]
Whenever $Q_i>0$,
\begin{equation}\label{tail}
 T_i\le(1+\delta^p)(2\delta)^p+\delta^p\lesssim\delta^p .
\end{equation}
Consequently $w_i\gtrsim1$ on this final interval, and
\begin{equation}\label{mass}
 \delta^{2p}\lesssim m\asymp\sum_i Q_i a_i\lesssim\delta^p,\qquad m\le1 .
\end{equation}
Let $k$ be the first index with $R_k\le\delta$.
Then $R_k^p\ge\delta^p/2$ or $r_{k-1}^p\ge\delta^p/2$, the latter being automatic if $k=1$.
Since $Q_i=1$ for $i\ge k$,
\[
 m\ge e^{-T_k}T_k,\qquad
 T_k\ge R_k^p+\delta^p\frac{r_{k-1}^p}{1+r_{k-1}^p}
 \gtrsim\delta^{2p}.
\]
The upper bounds follow from~\eqref{tail} and~\eqref{tel}.

The next choice cancels the radial term when we differentiate $s_i^{p-1}h_i$.
Write $x_i=h_i/s_i$, taking $x_i=0$ when $s_i=0$. For $x\in B$ put
\[
 \ell_x=\frac{p\,j(x)}{1+(p-1)\norm x^p},\qquad
 D(x,b)=b-\frac{(p-1)(\Phi(x+b)-\Phi(x))}{1+(p-1)\norm x^p}\,x .
\]
Young's inequality gives $\norm{\ell_x}\le1$. Now set
\begin{equation}\label{corr}
 G(h,b)_i=Q_i s_i D(x_i,b),\qquad \norm b\le1/4 .
\end{equation}
By \eqref{duality}, $\sup_x\norm{D(x,b)}=O(\norm b)$ and $\Lip_x D(\cdot,b)=o(1)$ as $b\to0$. The derivative in $b$ is bounded and uniformly continuous. Thus the homogeneous map $y_i\mapsto s_i D(x_i,b)$ has Lipschitz constant $o(1)$ by \eqref{polar}. If $n$ is the first index with $Q_n>0$, then $\sum_{Q_i>0}s_i^p=T_n\lesssim\delta^p$ by \eqref{tail}. Hence $D_bG$ acts coordinatewise, with
\[
 \norm{D_bG(h,b)-D_bG(h,b')}\le
 T_n^{1/p}\sup_{x\in B}\norm{D_bD(x,b)-D_bD(x,b')}.
\]
Applying the same estimate to the Taylor remainders justifies differentiation of~\eqref{corr}.

For fixed $\delta$, changes in the cutoffs cost $O_\delta(\norm b)\norm{h-h'}_E$ in $E$. Indeed $|Q_i-Q_i'|\le\delta^{-1}\norm{h-h'}_E$ and in the product difference one can take the factor $s_iD(x_i,b)$ from the input with larger cutoff. The remaining term has the smaller cutoff and is bounded using the homogeneous estimate. Thus $\Lip_hG(\cdot,b)\to0$.
This argument uses only the Lipschitz bounds on $Q_i$.

It remains to verify the uniform invertibility in~\eqref{test}.
Fix $u\in X$, put $v=D_bG(h,0)u$ and let a dot denote differentiation in direction $v$. Set $A_i=Q_i a_i\ell_{x_i}(u)$, with $A_0=0$. The choice of $\ell_x$ gives the scalar identity
\[
 p\,j(x)\big(u-\tfrac{p-1}p x\ell_x(u)\big)=\ell_x(u).
\]
Consequently
\begin{align*}
 v_i&=Q_i s_i\big(u-\tfrac{p-1}p x_i\ell_{x_i}(u)\big),\\
 D(r_i^p)[v]&=p\,j(h_i)v_i=A_i,\\
 \dot a_i&=A_i+E_i,\qquad E_i=\delta^p(1+r_{i-1}^p)^{-2}A_{i-1}.
\end{align*}
The radial terms cancel in
\begin{equation}\label{cancel}
 \dot B_i=s_i^{p-1}v_i+\tfrac{p-1}p x_i\dot a_i
         =Q_i a_i u+\tfrac{p-1}p x_i E_i .
\end{equation}
At $s_i=0$ both sides vanish by homogeneity. In these formulas $B_i=s_i^{p-1}h_i$ as in Lemma~\ref{regular}.

Let $Z_i=\sum_{j\le i}w_j B_j$. Since $\dot w_j=-w_j\sum_{i\ge j}\dot a_i$, absolute summation yields
\[
 DZ(h)v=\sum_i w_i\dot B_i-\sum_i Z_i\dot a_i .
\]
By \eqref{mass}, $\sum_i |E_i|\lesssim\delta^p m\norm u$. On the support of $A_i$,
\[
 \norm{Z_i-w_iZ}\le T_i+1-w_i\lesssim\delta^p .
\]
Using~\eqref{cancel}, we replace $Z_i$ by $w_iZ$ in the terms with $A_i$ and discard the terms with $E_i$.
The norm of the resulting error is at most
\[
  2\sum_i|E_i|+2\sum_{Q_i>0}T_i|A_i|\lesssim\delta^p m\norm u .
\]
Thus
\begin{equation}\label{rank}
 \begin{aligned}
 DZ(h)D_bG(h,0)&=m(I-Z\otimes f+\mathcal E),\qquad
       \norm{\mathcal E}\lesssim\delta^p,\\
 f&=m^{-1}\sum_i w_i Q_i a_i\ell_{x_i},\qquad \norm f\le1 .
 \end{aligned}
\end{equation}

If $r=\norm Z>0$, set $\theta=Z/r$ and $t=\chi(r)/m$. By \eqref{test} and \eqref{rank},
\[
 m^{-1}M_h=I+\theta\otimes g+\mathcal E,\qquad
 g=tj(\theta)-rf .
\]
At $r=0$ take $\theta=g=0$ and $t=0$. As $1+g(\theta)\ge1+t-r$, the inverse of $I+\theta\otimes g$ is
\[
 I-\frac{\theta\otimes g}{1+g(\theta)},\qquad
 \text{of norm at most }\ 1+\frac{t+r}{1+t-r}\le5 .
\]
Indeed, if $r\le4/5$ the quotient is at most $4$, and otherwise $t=1/m\ge1$ and the quotient is at most $2$. Choose $\delta$ so that $\norm{\mathcal E}<1/10$ uniformly. The Neumann series gives $\norm{M_h^{-1}}\le10/m$, uniformly bounded by \eqref{mass}. Lemma~\ref{lift} completes the proof.
\end{proof}

To prove Theorem~\ref{half}, write a vector in one copy of $X$ as $rx$ with $x\in S$ and $r\ge0$.
We keep $r$ as the first coordinate of the half-space and insert $x$ into a sphere factor supplied by Theorem~\ref{split}.
A change of direction from $x$ to $y$ should change the image by a distance comparable to $r\norm{x-y}$.
We achieve this at $r=2^n$ by using the $n$th factor and between consecutive scales by Lemma~\ref{flip}.

\begin{proof}[Proof of Theorem~\ref{half}]
We use the $p$-sum metric and the bijection $\Theta:E\to S\times Y$ from Theorem~\ref{split}. Set $\mathcal{Z}=\ell_p(\Z;E)$ and $(e_*,m_*)=\Theta(0)$.

Define
\begin{align*}
 \mathcal A&=\{u\in S^{\Z}:\textstyle\sum_j 2^{jp}\norm{u_j-e_*}^p<\infty\},\\
 \mathcal M&=\{m\in Y^{\Z}:\textstyle\sum_j 2^{jp}d_Y(m_j,m_*)^p<\infty\},
\end{align*}
with distances given by the same weighted $p$-sums of pairwise distances, raised to $1/p$. We obtain a bi-Lipschitz map
\[
 D:\mathcal{Z}\to\mathcal A\times\mathcal M,\qquad
 D(h)=(u,m),\quad (u_j,m_j)=\Theta(2^{-j}h_j).
\]
Apply the two bounds for $\Theta$ in each coordinate, take $p$th powers, multiply by $2^{jp}$ and sum. Comparing with zero proves membership. The inverse is $h_j=2^j\Theta^{-1}(u_j,m_j)$.

For $n\in\Z$ we insert $x\in S$ into the angular coordinates by
\[
 I_n(x,u)_j=\begin{cases}
 u_j,&j>n,\\x,&j=n,\\u_{j+1},&j<n.
 \end{cases}
\]
This is a bijection from $S\times\mathcal A$ onto $\mathcal A$. Its inverse reads off the $n$th entry and shifts the lower tail back. Direct calculation gives
\begin{align*}
 d_{\mathcal A}(I_n(x,u),I_n(y,v))^p
 &=2^{np}\norm{x-y}^p+\sum_{j>n}2^{jp}\norm{u_j-v_j}^p\\
 &\quad+2^{-p}\sum_{j\le n}2^{jp}\norm{u_j-v_j}^p.
\end{align*}
Also $d_{\mathcal A}(I_n(x,u),u)\le 2(\sum_{j\le n}2^{jp})^{1/p}\lesssim2^n$.

Let $P_{n,t}$ act on entries $n,n+1$ by the isotopy $A_t$ of Lemma~\ref{flip}. Since their weights have fixed ratio, these maps are uniformly bi-Lipschitz and satisfy
\[
 d_{\mathcal A}(P_{n,t}v,P_{n,s}v)\lesssim2^n|t-s|,\qquad
 P_{n,0}I_n=I_n,\quad P_{n,1}I_n=I_{n+1}.
\]
The last equality exchanges the two entries. For $D(h)=(u,m)$ put
\begin{equation}\label{Gr}
 G_r(x,h)=D^{-1}(P_{n,r/2^n-1}I_n(x,u),m)
 \quad(2^n\le r\le2^{n+1}).
\end{equation}
Set $G_0(x,h)=h$. The formulas in~\eqref{Gr} agree at common endpoints. Each $G_r$ for $r>0$ is a bijection onto $\mathcal{Z}$. We have
\begin{align}
 \norm{G_r(x,h)-G_r(y,k)}&\asymp r\norm{x-y}+\norm{h-k},\label{fixedr}\\
 \norm{G_r(x,h)-G_s(x,h)}&\lesssim|r-s|.\label{varyr}
\end{align}
The insertion identity gives \eqref{fixedr}. On each dyadic interval the weight $2^n$ cancels the speed $2^{-n}$ in \eqref{varyr}. Sum over intervening intervals for positive radii. At zero use
\[
 \norm{G_r(x,h)-h}\lesssim
 d_{\mathcal A}(P_{n,r/2^n-1}I_n(x,u),I_n(x,u))+
 d_{\mathcal A}(I_n(x,u),u)\lesssim r .
\]

Define
\[
 \Psi:X\oplus_p \mathcal{Z}\longrightarrow [0,\infty)\times \mathcal{Z},\qquad
 \Psi(rx,h)=(r,G_r(x,h)).
\]
This is bijective, since for $r>0$ we use $G_r^{-1}$ and at $r=0$ we retain $h$. If $0\le r\le s$, set $d=\norm{G_r(x,h)-G_s(y,k)}$. Inserting $G_r(y,k)$ and using \eqref{fixedr}--\eqref{varyr} yields
\[
 d\lesssim r\norm{x-y}+\norm{h-k}+s-r,\qquad
 r\norm{x-y}+\norm{h-k}\lesssim d+s-r.
\]
By~\eqref{polar} the map $\Psi$ is bi-Lipschitz.

Choose coordinate isometries $U:X\to \mathcal{Z}$ and $W:X\oplus_p\mathcal{Z}\to X$ with $W(0,Uh)=Jh$. Assign the $\mathcal{Z}$ coordinates to the range of $J$ in the required order and the first factor to the unused coordinates. Since $\Psi(0,k)=(0,k)$, we obtain
\[
   f=(\id_{\Rp}\times U^{-1})\Psi W^{-1},\qquad f^{-1}(0,h)=Jh.
   \qedhere
\]
\end{proof}

\begin{proof}[Proof of Theorem~\ref{main} for $\ell_p$, $1<p<\infty$, $p\ne2$]
Let $T:X\to V=\R\oplus_2 X$ separate the first coordinate. The two norms
\[
  \norm{(t,y)}_V=(|t|^2+\norm y_p^2)^{1/2},\qquad
  \norm{T^{-1}(t,y)}_p=(|t|^p+\norm y_p^p)^{1/p}
\]
are equivalent. Put $Je_n=e_{2n}$ on the tail. Theorem~\ref{half} and Remark~\ref{invtrace} give a bi-Lipschitz bijection $F_V:B_V\to S_V$ agreeing on $S_V$ with $D(t,y)=(t,Jy)$.

Set $F=R_T^{-1}F_VR_T$. Since $D$ preserves both norms, for $x\in S_X$ we have
\[
  F(x)=\frac{T^{-1}DTx}{\norm{T^{-1}DTx}_p}
      =T^{-1}DTx=(x_1,0,x_2,0,\ldots).
\]
This proves \eqref{trace}. The same argument works for any increasing injection of the tail coordinates with infinite complement.

For a complex sequence use the interleaving map $L$ from Section~\ref{intro}.
On the real coordinates choose the insertion sending the entries at positions $2n-1,2n$ to positions $4n-3,4n-2$ for $n\ge1$.
This fixes the first real coordinate and acts on the tail by an increasing injection with infinite complement.
It preserves both the real $\ell_p$ norm and the norm transported by $L$.
The radial factors in $R_L^{-1}FR_L$ therefore cancel on the complex sphere and give~\eqref{trace}.
\end{proof}

\section{The space \texorpdfstring{$\ell_1$}{ℓ1}}\label{onesec}

For the three remaining spaces we construct positively homogeneous maps onto a half-space.
In this case normalization gives a direct formula for the map of the ball onto the sphere.
Throughout this section $\Rp\times X$ carries the sum metric.

\begin{lemma}\label{homogeneous}
Suppose $\Phi:X\to\Rp\times X$ is a positively homogeneous bi-Lipschitz bijection, with inverse $\Psi$. For $x\in B_X$ and $u\in S_X$, set
\begin{equation}\label{homformula}
 F(x)=\frac{\Psi(1-\norm x,x)}{\norm{\Psi(1-\norm x,x)}},
 \qquad F^{-1}(u)=\frac{v}{s+\norm v},\quad (s,v)=\Phi(u).
\end{equation}
These are mutually inverse bi-Lipschitz maps between $B_X$ and $S_X$.
\end{lemma}
\begin{proof}
The map $x\mapsto(1-\norm x,x)$ is a bi-Lipschitz homeomorphism from $B_X$ onto the closed upper hemisphere of $\R\oplus_1X$. Its inverse is the second projection.

Homogeneity makes the normalized maps induced by $\Phi$ and $\Psi$ inverse to one another. On unit vectors the image norms before normalization are bounded below by $1/\Lip\Psi$ and $1/\Lip\Phi$, respectively. Apply \eqref{polar}.
\end{proof}

We now work in real $\ell_1$.
Write $w^+=\max(w,0)$ and $w^-=\max(-w,0)$. We use the positive-part recursion familiar from Lindley's equation \cite{Li}. We retain a second sequence so that the recursion can be reversed.

\begin{proposition}\label{summable}
For $X=\ell_1$ there is a positively homogeneous bijection $\Phi:X\to\Rp\times X$ with both Lipschitz constants at most $3$. The induced map \eqref{homformula} satisfies $\Lip F\le12$ and $\Lip F^{-1}\le6$.
\end{proposition}
\begin{proof}
Given $u\in\ell_1$, put $a_0=0$ and define
\begin{equation}\label{lind}
 w_j=u_j+a_{j-1},\qquad a_j=w_j^+,\qquad b_j=w_j^-,
 \qquad v_j=w_j-a_{j+1}.
\end{equation}
In~\eqref{lind} the inequalities $|a_j-a_{j-1}|\le|u_j|$ and $b_j\le|u_j|$ show that $s=\lim_j a_j$ exists and $b\in\ell_1$. Subtracting the formulas for two consecutive states gives
\begin{equation}\label{vformula}
                  v_j=-u_{j+1}-b_j-b_{j+1}.
\end{equation}
Thus $\Phi(u)=(s,v)$ belongs to $\Rp\times\ell_1$.

To recover $u$ from $(s,v)\in\Rp\times\ell_1$, take $a_0=0$ and
\begin{equation}\label{backwards}
 a_j=\max\left\{0,\ \sup_{m\ge j}\sum_{i=j}^m v_i,\ s+\sum_{i=j}^\infty v_i\right\}
                       \quad(j\ge1).
\end{equation}
We have $a_j=(v_j+a_{j+1})^+$ and $|a_j-s|\le\sum_{i\ge j}|v_i|$. Two such solutions coincide, since their absolute difference is nondecreasing and tends to zero. Set
\[
  w_j=v_j+a_{j+1},\qquad u_j=w_j-a_{j-1},\qquad b_j=w_j^-\le|v_j|.
\]
Equation~\eqref{vformula} gives $u\in\ell_1$. The identities for $w_j$ and uniqueness give both inverse relations.

For the Lipschitz estimates, let $\Delta$ denote the difference between the quantities associated with two inputs. Since $|\Delta a_j|+|\Delta b_j|=|\Delta w_j|$, summing first with $w_j=u_j+a_{j-1}$ and then with $w_j=v_j+a_{j+1}$ gives
\begin{align}
 |\Delta s|+\sum_j|\Delta b_j|&\le\norm{\Delta u}_1,\label{sforward}\\
 |\Delta a_1|+\sum_j|\Delta b_j|&\le|\Delta s|+\norm{\Delta v}_1.\label{sback}
\end{align}
In particular, \eqref{vformula} and $u_1=a_1-b_1$ yield
\begin{align}
 \norm{\Delta v}_1&\le3\norm{\Delta u}_1-|\Delta u_1|-|\Delta b_1|-2|\Delta s|,\label{vsharp}\\
 \norm{\Delta u}_1&\le2|\Delta s|+3\norm{\Delta v}_1-|\Delta a_1|.\label{usharp}
\end{align}
These imply the half-space bounds. All formulas commute with multiplication by a nonnegative scalar.

To estimate the effect of normalization, apply $|w_j-t|=b_j+|a_j-t|$ for $t=a_{j-1}$ and $t=a_{j+1}$. The sums of absolute increments differ by $a_1$, so
\[
 \norm u_1=\norm v_1+a_1,\qquad
 \tfrac12\norm u_1\le s+\norm v_1\le2\norm u_1 .
\]
The inequalities follow from \eqref{sforward} and \eqref{sback} with second input zero.

For $v=x$ and $s=1-\norm x_1$, set $D=\norm u_1=\norm x_1+a_1$. For $\norm u_1=1$, set $K=s+\norm v_1=1+s-a_1$. Both denominators are at least $1/2$. By \eqref{usharp} and \eqref{vsharp}, respectively,
\begin{align*}
 \norm{\Delta u}_1+|\Delta D|&\le6\norm{\Delta x}_1,\\
 \norm{\Delta v}_1+|\Delta K|&\le3\norm{\Delta u}_1.
\end{align*}
For the second estimate use $|\Delta a_1|\le|\Delta u_1|$.
If $\norm z\le d$ and $\norm{z'}\le d'$ with $d,d'>0$, then
\[
 \left\|\frac{z}{d}-\frac{z'}{d'}\right\|
 \le \frac{\norm{z-z'}+|d-d'|}{\max\{d,d'\}} .
\]
Applying this inequality to $u/D$ and $v/K$ gives the respective bounds $12$ and $6$.
\end{proof}

By Lemma~\ref{homogeneous} and Proposition~\ref{summable} this proves Theorem~\ref{main} for real $\ell_1$.
The complex case follows from~\eqref{transfer} by interleaving the real and imaginary parts.

We next determine the two Lipschitz constants of this particular map.
\begin{proposition}\label{exactone}
The real map $F$ in Proposition~\ref{summable} satisfies $\Lip F=12$ and $\Lip F^{-1}=6$.
\end{proposition}
\begin{proof}
Take $1/2<r<1$, set $s=1-r$ and fix $0<\delta<s$. For $x=-(r-\delta)e_1-\delta e_3$, formula~\eqref{backwards} gives
\[
       \Psi(s,x)=(s-r)e_1+(s-\delta)e_2+\delta e_4,
           \qquad \norm{\Psi(s,x)}_1=r .
\]
If $0<h<\min(\delta,(r-s)/2)$, replacing $x$ by $x+he_3$ increases $s$ by $h$ and changes $\Psi$ by $h(2e_1+2e_2-e_4)$. The denominator in \eqref{homformula} becomes $r-h$. Consequently
\[
       \frac{\norm{F(x+he_3)-F(x)}_1}{h}
          =\frac{\norm{2e_1+2e_2-e_4+F(x)}_1}{r-h}.
\]
Let $r\downarrow1/2$ and $\delta,h\downarrow0$ under these constraints. Then $F(x)\to e_2$ and the quotient tends to $12$.

For the inverse, let $t>0$, $Z=2+8t$ and take the two unit vectors
\[
 u=Z^{-1}(1,-1-2t,0,t,-2t,0,t,-2t,0,\ldots),
 \qquad u'=u+h(e_4-e_7),
\]
where $0<h<t/Z$. Both forward recursions give $s=0$ and $a_1=1/Z$. Only coordinates $3,\ldots,8$ of $v$ change, by $h(-1,1,1,1,-1,-1)$. Hence
\[
 \frac{\norm{F^{-1}(u')-F^{-1}(u)}_1}{\norm{u'-u}_1}
   =\frac{3}{1-1/Z}\longrightarrow 6\qquad(t\downarrow0).
\]
Proposition~\ref{summable} supplies the reverse bounds.
\end{proof}

A smaller forward constant is possible if we allow the Lipschitz constant of the inverse to increase.
For a real Banach space $X$ put
\[
    \lambda(X)=\inf\{\Lip F:F:B_X\to S_X
                    \text{ is a bi-Lipschitz bijection}\}.
\]
We impose no uniform bound on $\Lip F^{-1}$.

\begin{proposition}\label{lowerq}
For $1\le p<\infty$ we have $\lambda(\ell_p)\ge 2^{1+1/p}$, and $\lambda(c_0)\ge2$.
\end{proposition}
\begin{proof}
Fix a bi-Lipschitz bijection $F$ and put $a=F(0)$. Let $P_n$ be the projection onto the first $n$ coordinates, with unit ball $B_n$ and sphere $S_n$ in its range. Define $D_n:B_n\to S_X$ by
\[
       D_n(ru)=F(rF^{-1}(u))\quad(0<r\le1,\ u\in S_n),
          \qquad D_n(0)=a .
\]
Since $\norm{F^{-1}(u)}\le1$, $D_n$ is continuous at zero. The map $P_nD_n$ fixes $S_n$. If it missed zero, normalization would retract $B_n$ onto $S_n$, contrary to Brouwer's theorem.

For large $n$, $P_na\ne0$. Choose $0<r<1$ and $u\in S_n$ with $P_nq=0$ for $q=D_n(ru)$. Split the segment $[0,F^{-1}(u)]$ at $rF^{-1}(u)$ to obtain
\[
 \Lip F\ge\Lip F\,\norm{F^{-1}(u)}
        \ge\norm{a-q}+\norm{q-u}.
\]
Disjoint supports give, in $\ell_p$,
\[
 \norm{q-u}=2^{1/p},\qquad
 \norm{a-q}\ge(\norm{P_na}^p+1)^{1/p}-\norm{a-P_na}.
\]
In $c_0$ the corresponding bounds are $1$ and $1-\norm{a-P_na}$. Let $n\to\infty$.
\end{proof}

\begin{proposition}\label{upperq}
For real $\ell_1$ one has
\[
                           4\le\lambda(\ell_1)\le 2\mathrm e .
\]
\end{proposition}
\begin{proof}
Proposition~\ref{lowerq} gives the lower bound. Write $X=\ell_1$, $B=B_X$ and $S=S_X$. For the upper bound we map a concentric ball onto all but a small cap of $S$ and use the remaining annulus to fill the cap.

We first construct a bi-Lipschitz bijection
\[
       C:[0,1]\times S\longrightarrow B,\qquad C(0,u)=u.
\]
Normalize the map from Proposition~\ref{summable} on $S$ and extend radially. This identifies $(B,S)$ with
\[
  \big(\{(s,x):s\ge0,\ s+\norm x\le1\},\ \{(s,x):s\ge0,\ s+\norm x=1\}\big).
\]
For $r=\norm x$ use the piecewise affine map
\[
 (\sigma,\rho)=
 \begin{cases}
      (s,2r),&s+2r\le1,\\
      (2s+2r-1,1-s),&s+2r\ge1 .
 \end{cases}
\]
The two triangles map onto the two parts of the unit square cut by $\sigma+\rho=1$. The formulas agree along the cut and send $s+r=1$ to $\sigma=1$. Since $r\le\rho\le2r$, the map $(s,ru)\mapsto(\sigma,\rho u)$ is bi-Lipschitz by \eqref{polar}.

Reflect $\sigma$ and apply \eqref{homformula} in the second coordinate. The inverse $H:[0,1]\times S\to B$ maps $\{0\}\times S$ onto $S$. Set $C(t,u)=H(t,H(0,\cdot)^{-1}u)$.

Fix $\mathrm e^{-1}<r_0<1$ and write $c=(r_0\log(1/r_0))^{-1}$. For $r_0<r_1<1$ define
\[
 t(r)=
 \begin{cases}r/r_0,&0\le r\le r_0,\\
 cr\log(1/r),& r_0\le r\le r_1 .
 \end{cases}
\]
Identify $\R\oplus_1X$ with $X$ by concatenation. For $u\in S$ define
\[
 A(ru)=
 \begin{cases}
   (1-t(r),\,t(r)u),&0\le r\le r_0,\\
   (t(r)-1,\,t(r)u),&r_0\le r\le r_1.
 \end{cases}
\]
The formulas agree at $r_0$ and cover the part of $S$ with first coordinate at least $-1+t(r_1)$. That coordinate is strictly decreasing with absolute slope bounded below, since $r_0>\mathrm e^{-1}$. Its inverse is therefore Lipschitz. Now $\inf_{0<r\le r_1} t(r)/r>0$ and \eqref{polar} give a Lipschitz inverse.

To bound $\Lip A$, write $q(r)=t(r)/r$ and $q(0)=1/r_0$. Along a line segment $x$ put $r=\norm x$. Since $|r'|\le\norm{x'}$, we have almost everywhere off $r=r_0$
\[
   \norm{(A\circ x)'}\le
       \big(|t'(r)|+q(r)+r|q'(r)|\big)\norm{x'}.
\]
The coefficient is $2/r_0\le2c$ on the inner interval. On the outer interval,
\[
    q(r)=c\log(1/r),\qquad t'(r)=q(r)-c<0,\qquad
    |t'|+q+r|q'|=2c.
\]
At constant radius the bound follows directly. The radius is convex along the segment and each formula is Lipschitz, so integration gives $\Lip A\le2c$.

We now take $\eta>0$ small enough that $r_1=1-\eta^2>r_0$. Put $\delta=t(r_1)$. On $(1-\eta)B$ use $x\mapsto A(r_1x/(1-\eta))$. On the outer annulus use
\[
  (1-\eta+\eta\tau)u\longmapsto
        \big(-1+\delta\norm{C(\tau,u)},\ \delta C(\tau,u)\big).
\]
The annulus maps onto the remaining closed cap. The maps agree along the seam since $C(0,u)=u$. By \eqref{polar} the annular map is bi-Lipschitz, with forward bound
\[
 L_\eta=2\delta\Lip(C)\big(\eta^{-1}+2/(1-\eta)\big)
\]
for the sum metric on the cylinder.

Splitting a line segment at its intersections with the inner ball gives the larger of the two forward bounds. For the inverse take $y$ in the cap and $z$ outside. Move $y$ radially in its tail coordinate to the edge point $w$, choosing any direction at the pole. Then
\[
 \norm{y-w}=2|y_1-w_1|\le2\norm{y-z},\qquad
 \norm{w-z}\le3\norm{y-z}.
\]
This gives a global Lipschitz inverse. Since $\delta=O(\eta^2)$ for fixed $r_0$, we conclude that
\[
 \lambda(\ell_1)\le
 \lim_{r_0\downarrow\mathrm e^{-1}}\lim_{\eta\downarrow0}
 \max\{2cr_1/(1-\eta),L_\eta\}
 =\lim_{r_0\downarrow\mathrm e^{-1}}2c=2\mathrm e .
 \qedhere
\]
\end{proof}

\section{The spaces \texorpdfstring{$c_0$ and $\ell_\infty$}{c0 and ℓ∞}}\label{zerosec}

We identify $\R\oplus_\infty X$ with $X$ by placing the scalar before the sequence.
For a real sequence in $c_0$ the successive maxima of the coordinates have a nonnegative limit.
For a bounded sequence this limit can be negative.
Subtracting the limit superior of the sequence gives a nonnegative first coordinate in both cases.

\begin{proposition}\label{bounded}
For $X=c_0$ or $\ell_\infty$, the following map is a positively homogeneous bi-Lipschitz bijection $\R\oplus_\infty X\to\Rp\times X$. Given $(a,x)$, put
\begin{align*}
 M_1&=a,& M_{n+1}&=\max(M_n,x_n),& b&=\sup_n M_n,\\
 r_n&=M_n-b,&y_n&=-x_n+r_n+r_{n+1},&s&=b-\limsup_n x_n.
\end{align*}
Then $\Phi_\infty(a,x)=(s,y)$ satisfies $x+y\in c_0$.
\end{proposition}
\begin{proof}
Work first in $\ell_\infty$. Since $r_n\uparrow0$, we have $x+y\in c_0$. Thus $s\ge0$ and the output recovers $b=s-\liminf_n y_n$.

Given $s\ge0$ and bounded $y$, use this $b$ and set
\[
 r_n=\min\{0,b+\inf_{j\ge n}y_j\},\qquad
 a=b+r_1,\qquad x_n=-y_n+r_n+r_{n+1}.
\]
Then $r_n\uparrow\min(0,s)=0$. The two recursions are equivalent, since
\[
 \max\{r_n,x_n-b\}=r_{n+1}
 \quad\Longleftrightarrow\quad
 \min\{r_{n+1},b+y_n\}=r_n .
\]
Both sides express the same two inequalities, with equality in at least one. Iterating the minimum to infinity gives exactly the displayed formula for $r_n$. This proves both inverse identities.

For two inputs set $d=\max(|\Delta a|,\norm{\Delta x}_\infty)$ and $\eta=\norm{\Delta y}_\infty$. Suprema, infima, limit superiors and limit inferiors are $1$-Lipschitz. Hence
\[
 |\Delta s|\le2d,\qquad \eta\le5d,\qquad
 d\le2|\Delta b|+3\eta\le2|\Delta s|+5\eta .
\]
Finally $x\in c_0$ if and only if $y\in c_0$, in which case $s=b$.
\end{proof}

By Proposition~\ref{bounded}, both real spaces admit a positively homogeneous bi-Lipschitz homeomorphism onto $\Rp\times X$.
Apply Lemma~\ref{homogeneous} with the sum metric on the target.
The interleaving map from Section~\ref{intro} gives the result over the complex field as well.
This completes the proof of Theorem~\ref{main}.

The relation $x+y\in c_0$ in Proposition~\ref{bounded} also allows us to use a copy of $c_0$ which need not be complemented.
In the following statement we regard complex spaces as real.

\begin{theorem}\label{ccriterion}
Suppose that $U$ contains a real subspace isomorphic to $c_0$ and $Y$ is a closed real hyperplane of $U$. Then
\[
                 B_U\BL S_U\quad\Longleftrightarrow\quad U\BL Y .
\]
\end{theorem}
\begin{proof}
The forward implication follows from Proposition~\ref{inversion}.
Conversely, suppose that $U\BL Y$ and let $W\subset U$ be isomorphic to $c_0$.
Then $W\cap Y$ has codimension at most one in $W$.
Every hyperplane of $c_0$ is isomorphic to $c_0$, as one sees by solving for a coordinate with nonzero coefficient.

We may therefore choose an isomorphic embedding $j:c_0\to Y$. Hahn--Banach extensions of the coordinates of $j^{-1}$, with their norms preserved, give
\[
 Q:Y\to\ell_\infty,\qquad Qjz=z\quad(z\in c_0).
\]
For $(a,h)\in\R\oplus Y$, set
\[
 (s,y)=\Phi_\infty(a,Qh),\qquad
            T(a,h)=(s,-h+j(y+Qh)).
\]
The argument of $j$ belongs to $c_0$. If $T(a,h)=(s,k)$ then $Qk=y$. Conversely, for arbitrary $(s,k)\in\Rp\times Y$ set
\[
 (a,z)=\Phi_\infty^{-1}(s,Qk),\qquad h=-k+j(z+Qk).
\]
Again $z+Qk\in c_0$ and $Qh=z$. Substitution gives both inverse identities. Both maps are Lipschitz, since $j$ is bounded in the supremum norm. Thus
\[
   \Rp\times Y\BL\R\oplus Y\BL U\BL Y .
\]
Proposition~\ref{inversion} now gives $B_U\BL S_U$.
\end{proof}

Theorem~\ref{main} has the following consequences.

\begin{corollary}\label{introcor}
If $U$ contains a complemented subspace isomorphic to a space in Theorem~\ref{main}, then $B_U\BL S_U$.
In particular, the result holds for $c_0(\Gamma)$ and $\ell_p(\Gamma)$ for every infinite set $\Gamma$ and $1\le p\le\infty$, $p\ne2$.
\end{corollary}
\begin{proof}
By~\eqref{transfer} we may write $U=Z\oplus_1 X$, where $X$ is one of the spaces in Theorem~\ref{main}. Given a bi-Lipschitz bijection $F:B_X\to S_X$ define, for $(z,x)\in B_U$ and $t=1-\norm z$,
\[
      \widehat F(z,x)=
      \begin{cases}
        (z,tF(x/t)),&t>0,\\
        (z,0),&t=0 .
      \end{cases}
\]
Each fiber of the ball over $z$ maps onto the corresponding fiber of the sphere. Replacing $F$ by $F^{-1}$ gives the inverse. For $0<t\le t'$ and $\norm{x'}\le t'$,
\[
 t\norm{x/t-x'/t'}\le\norm{x-x'}+t'-t,\qquad
 t'-t\le\norm{z-z'} .
\]
Add $t'-t$ for the change in the outer scalar. The estimate works in both directions. At $t=0$ the second coordinates differ by at most $t'$.

For infinite $\Gamma$, project onto any countably infinite subset of coordinates.
\end{proof}

For $\ell_p(\Gamma)$ with $1<p<\infty$ and $p\ne2$, the map on the sphere obtained in this way is still an isometry.
Indeed, it acts as~\eqref{trace} on the chosen coordinates and fixes the others, so it preserves both the sum norm and the original norm.

\begin{corollary}\label{move}
Let $X=\ell_p(\N)$, $1<p<\infty$, $p\ne2$, and let $F$ be as in \eqref{trace}. There is a bi-Lipschitz involution $T$ of $B_X$ with
\[
  \sup_{x\in S_X}\norm{Tx}_p\le 1-\frac{2^{1/p}}{\Lip F},
  \qquad \Lip T\le\Lip F\,\Lip F^{-1}.
\]
\end{corollary}
\begin{proof}
Let $U$ interchange each odd coordinate and its even successor. Put $T=F^{-1}UF$. For $x,y\in S_X$ the supports of $UF(x)$ and $F(y)$ are disjoint, so
\[
       \Lip F\,\norm{Tx-y}_p\ge\norm{UF(x)-F(y)}_p=2^{1/p}.
\]
Taking the infimum over $y$ gives the result since $\dist(Tx,S_X)=1-\norm{Tx}_p$.
\end{proof}
\section*{AI Declaration}
During the preparation of this work, the author used GPT-6.3
Astra to assist with language editing and the
development and refinement of mathematical arguments.
The author reviewed and revised the AI-assisted material,
independently checked the mathematical arguments and references,
and takes full responsibility for the accuracy, integrity,
and content of the final manuscript.

\Needspace{16\baselineskip}

\end{document}